\def \version {2026 -- 12 -- 08}

\documentclass[12pt,a4paper]{article}
\usepackage{geometry}
\usepackage{amsmath,amssymb,amsthm}
\usepackage{lineno}
\usepackage{comment}

\def \msk {\medskip}
\def \bsk {\bigskip}
\def \nin {\noindent}

\newtheorem{Theorem}{Theorem}
\def \btm {\begin{Theorem}}
\def \etm {\end{Theorem}}
\newtheorem{Lemma}[Theorem]{Lemma}
\def \blm {\begin{Lemma}}
\def \elm {\end{Lemma}}
\newtheorem{Proposition}[Theorem]{Proposition}
\def \bpn {\begin{Proposition}}
\def \epn {\end{Proposition}}
\newtheorem{con}[Theorem]{Conjecture}
\def \bcj {\begin{con}}
\def \ecj {\end{con}}
\newtheorem{cor}[Theorem]{Corollary}
\def \bcr {\begin{cor}}
\def \ecr {\end{cor}}
\newtheorem{Example}[Theorem]{Example}
\def \bex {\begin{Example}\rm }
\def \eex {\end{Example}}
\newtheorem{Definition}[Theorem]{Definition}
\def \bdf {\begin{Definition}\rm }
\def \edf {\end{Definition}}
\newtheorem{Remark}[Theorem]{Remark}
\def \brm {\begin{Remark}\rm }
\def \erm {\end{Remark}}
\newtheorem{Construction}[Theorem]{Construction}
\def \bcs {\begin{Construction}\rm }
\def \ecs {\end{Construction}}
\def \bpf {\begin{proof}}
\def \epf {\end{proof}}

\newcommand{\ceil}[1]{\left\lceil #1 \right\rceil}
\newcommand{\floor}[1]{\left\lfloor #1 \right\rfloor}

\def \AT {\mathrm{AT}}

\def \mop {\mathrm{mp}}
\def \tur {Tur\'an}
\def \rmr {\mathrm{R}}
\def \rmmp {\mathrm{mp}}

\begin{document}

\title{The Albertson--Tur\'an problem\\
 and degree-monotone paths}
\author{Yair Caro$^1$ and \vspace*{1ex} Zsolt Tuza$^{2,3}$
~~~ \\
\normalsize $^1$ Department of Mathematics, University of Haifa-Oranim\\
\normalsize Tivon, \vspace*{1ex} Israel \\ 
\normalsize $^2$ HUN-REN Alfr\'ed R\'enyi Institute of Mathematics\\
\normalsize Budapest, \vspace*{1ex} Hungary \\
\normalsize $^3$ Department of Computer Science and Systems Technology \\ \normalsize \vspace*{1ex} University of Pannonia, Veszpr\'em, Hungary}
\date{\small Latest update on \version}
\maketitle


\begin{abstract}
	We investigate two closely related Tur\'an-type extremal problems on graphs of order $n$.
	Despite that they look much different, they turn out to be closely related in both quantitative and structural sense.
	
	The first problem is the determination of the chromatic-constrained Albertson--Tur\'an function
\[
  \AT_r(n, s) = \max\{e(G) : |V(G)| = n, \, \chi(G) \leq r, \, \rmr (G) \leq s\}
\]
	where $\rmr (G)$ denotes the number of edges joining vertices of equal degree.
	Important role is played throughout by the function
\[
  Q_r(n) = \min \, \bigl\{ \, \sum_{i=1}^r \binom{a_i}{2} : 1 \leq a_1 < \dots < a_r,\; \sum_{i=1}^r a_i = n\bigr\} \,.
\]
	We establish a general lower bound on $\rmr (G)$ for $r$-colorable graphs which have more than $\binom{n}{2} - Q_r(n)$ edges.
	As an application, we prove the equality $\AT_r(n, s) = \binom{n}{2} - Q_r(n)$ above an explicit threshold on $n$, even when $s = s(n) = o(n^2)$.
	
	Second, denoting by $\rmmp (G)$ the maximum order of a degree-mono\-tone path in $G$, we study the extremal function
\[
  g(n, r+1) = \max\{e(G) : |V(G)| = n,\, \rmmp (G) \leq r\} \,.
\]
	We establish basic bounds $f(n, r+1) \leq g(n, r+1) \leq T_r(n)$, where $T_r(n)$ is the $r$-partite Tur\'an number and $f(n, r+1) = \binom{n}{2} - Q_r(n)$ arises from complete $r$-partite graphs with pairwise distinct part sizes.
	With an elementary proof via balanced Tur\'an graphs we show that $g(n, r+1) = f(n, r+1)$ holds above an explicit threshold derived from the Caro--Lauri--Zarb bound.
	
	Finally, we connect the two problems via repeated-degree edges to obtain
\[
  g(n, r+1) = \AT_r(n, s) = f(n, r+1) = \binom{n}{2} - Q_r(n)
\]
	for every fixed $r \geq 1$, every $s = o(n^2)$, and all sufficiently large $n$.

\bsk

\nin

\bsk

\nin
(primary),
05C15
(secondary)

\end{abstract}

\section{Introduction}

	Understanding how degree constraints interact with edge density is a central theme in extremal graph theory.
	An example is Albertson's irregularity measure $\sum_{uv \in E(G)} |d_G(u) - d_G(v)|$ introduced in \cite{Alb97} ($d_G$ denoting vertex degree), where he proved that the maximum of this sum over graphs $G$ of order $n$ is less than $\frac{4}{27} n^3$.
	More closely to the classical Tur\'an Theorem \cite{T}, Albertson \cite{Alb} initiated the study of maximizing the number of edges in an $n$-vertex graph having no edges joining vertices of the same degree. 
	Since Albertson's original formulation imposed no bound on the chromatic number $\chi(G)$, in this setting the extremal graphs can employ arbitrarily many distinct degree layers.
	Consequently, without a chromatic parameter, Albertson's problem yielded only asymptotic and approximate results (with an error term of order $\sqrt{n}$ unless $n$ is a triangular number) rather than exact edge counts for all sufficiently large~$n$.

	In this paper we impose a chromatic number bound $\chi(G) \leq r$ and simultaneously allow up to $s$ repeated-degree edges.
	Let us denote
\[
  \mathrm{R}(G) = |\{uv \in E(G) : d_G(u) = d_G(v)\}| \,.
\]
	This leads to the chromatic-constrained Albertson--Tur\'an extremal function
\[
  \AT_r(n, s) = \max\{e(G) : |V(G)| = n,\, \chi(G) \leq r,\, \mathrm{R}(G) \leq s\} \,.
\]
	The restriction $\chi(G) \leq r$ anchors the structure of dense graphs near the $r$-partite Tur\'an graph $T(n, r)$.
	We will exactly determine $\AT_r(n, s)$ above an explicit threshold in $n$, not only for fixed $s$ but even when $s = s(n) = o(n^2)$.

	A second, formally quite different extremal problem concerns degree-mono\-tone paths.
	Inspired by the Erd\H{o}s--Szekeres theorem on monotone subsequences, Caro, Lauri, and Zarb \cite{CLZ-a,CLZ-b} defined a path $v_1 v_2 \dots v_\ell$ in $G$ to be \emph{degree-monotone} if either $d_G(v_1) \leq \dots \leq d_G(v_\ell)$ or $d_G(v_1) \geq \dots \geq d_G(v_\ell)$, and denoted by $\rmmp (G)$ the maximum order (number of vertices) of such a path.
	For $r \geq 2$, the corresponding Tur\'an-type extremal function is
\[
  g(n, r+1) = \max\{e(G) : |V(G)| = n,\, \rmmp (G) \leq r\} \,.
\]
	Any path contained entirely within a single degree layer is automatically degree-monotone.
	Therefore a graph avoiding a degree-monotone path of order $r+1$ cannot contain a path of order $r+1$ inside the subgraph spanned by its repeated-degree edges.
	By the Erd\H{o}s--Gallai theorem~\cite{EG}, this forces $\mathrm{R}(G) \leq \frac{r-1}{2}n = O(n)$, creating a direct bridge to the Albertson--Tur\'an problem.
	
	The case $r=1$ admits only the edgeless graph of order $n$ for both problems; i.e., $\AT_1(n, s) = g(n, 2) = 0$.
	In order to avoid this triviality we will assume $r\geq 2$ throughout.

\paragraph{Functions of central importance.}

	Using the parameter $r \in \mathbb{N}$ we define
\[
  Q_r(n) := \min \, \bigl\{ \, \sum_{i=1}^r \binom{a_i}{2} : 1 \leq a_1 < \dots < a_r,\; \sum_{i=1}^r a_i = n\bigr\}
\]
	and introduce its complementary function $f(n,r+1) := \binom{n}{2} - Q_r(n)$.
	While the two forms mean the same value, in the sequel we mostly use $f(n,r+1)$, and prefer to write $\binom{n}{2} - Q_r(n)$ at places where some local calculations occur.
	
	The function $f(n,r+1)$ plays a crucial role in the present study; its importance is illustrated by the following extract from our main findings:

\btm
	For any integer $r\geq 2$ and any function $s = s(n)$ satisfying $s = o(n^2)$ (possibly constant), there is a threshold $N(r,s)$ such that
\[
  \AT_r(n,s) = f(n, r + 1) = g(n, r + 1) =
		  \binom{n}{2} - \Bigl( \, \sum_{i=0}^r \binom{t+i}{2} \Bigr) + \binom{t+r-q}{2}
\]
	holds for all $n>N(r,s)$ of the form $n=tr+\binom{r}{2}+q$, $0\leq q\leq r-1$; moreover, the extremal graph is unique and the same for both $\AT_r(n,s)$ and $g(n, r + 1)$.
\etm

	Unexpectedly, the condition $s=o(n^2)$ is strong enough to ensure that $N(r,s)$ is a finite number, i.e., it does not tend to infinity with $s$.

	In order to make the proof more transparent, in a large part of the text we discuss the problem of repeated-degree edges and of degree-monotone paths separately.
	Along the way also explicit conditions (thresholds) will be derived which ensure $\AT_r(n,s) = f(n, r + 1)$ and $g(n, r + 1) = f(n, r + 1)$, respectively.
	
	Let us close this introduction with a universal lower-bound construction that works for both problems.

\brm
\label{r:LB}
	In a complete $r$-partite graph $G$ of order $n$ with part sizes $a_1,\dots,a_r$ the degree of vertices in the $i$-th vertex class is $n-a_i$. Hence if the $a_i$ are mutually distinct, then $G$ has no repeated-degree edges, thus
	\begin{itemize}
		\item $G$ satisfies the conditions for $\AT_r(n,s)$ with any $s\geq 0$, and
		\item $G$ contains no degree-monotone paths on more than $r$ vertices.
	\end{itemize}
	Consequently, choosing $G$ to attain the minimum for $Q_r(n)$, it follows that both $\AT_r(n,s) \geq f(n,r+1)$ and $g(n,r+1) \geq f(n,r+1)$ are valid.
\erm

Based on this, the task is to prove that $f(n,r+1)$ is an upper bound if $n$ is large with respect to $r$ and $s$.

\paragraph{Organization of the paper.}

	After the illustrative example of $r=2$, in the next section we give the explicit formula for $f(n,r+1) = \binom{n}{2} - Q_r(n)$.
	In Section~\ref{sec:at} we establish a general lower bound on $\mathrm{R}(G)$ for $r$-colorable graphs of order $n$ which have more than $f(n,r+1)$ edges (Lemma \ref{l:R-LB}), and deduce the exact value of $\AT_r(n, s)$ with an explicit threshold $N(r, s)$ (Theorem \ref{thm:at}).
	In Section~\ref{sec:dmp}
	we derive basic estimates on $g(n, r+1)$ for any $r$
	(Lemmas \ref{l:g-LB-UB} and~\ref{l:chi-mp}) and
	prove that the equality $g(n, r+1) = f(n, r+1)$ is valid above an explicit threshold (Theorem \ref{thm:g=f} and Corollary \ref{cor:clz}).
	In Section \ref{sec:f=g=at} we combine Lemma~\ref{l:R-LB} with the Erd\H{o}s--Gallai theorem to unify the two extremal problems (Theorem~\ref{thm:unified}).
	In the concluding Section \ref{sec:last} we put remarks on extremal uniqueness and raise some open questions.

\paragraph{Some notation.}

We denote by $e(G)$ the number of edges in graph $G$, and write $T_r(n) := e(T(n, r))$ for the $r$-partite \tur\ graph, in which each part has $\floor{n/r}$ or $\ceil{n/r}$ vertices.

\section{Example and explicit formula for $f(n,r+1)$}
\label{sec:exa}

	Before deriving a formula for $f(n,r+1)$, let us observe what happens where $r=2$.

\bex
	Assume $r=2$, and consider graphs on $n$ vertices.
	If there is a vertex $v$ in $G$ having two neighbors $x$ and $y$ with $d_G(x) \leq d_G(v) \leq d_G(y)$ then $\rmmp(G)>2$.
	Otherwise each $e=xy$ with $d_G(x) = d_G(y)$ is an isolated edge.
	Hence $\rmmp(G) < 3$ implies that $G$ is bipartite, where the vertex classes consist of the ends of edges with smaller and larger degree, respectively.
	\begin{itemize}
		\item If $n = 2t+1$, then the maximum number of edges in a bipartite graph of order $n$ is $t(t+1) = \frac{1}{4}(n^2-1)$.
		This equals $\AT_2(n,0)$ and also $g(n,3)$ because each edge has degrees $t$ and $t+1$ at its two ends, hence no degree-monotone path occurs on more than two vertices, neither any edge with equal degrees at its two ends.
		\item If $n = 2t$, then the largest bipartite graph of order $n$ has vertex partition $(t,t)$ with $t^2 = n^2\!/4$ edges, but for $t\geq 2$ more than one edge should be removed to eliminate all repeated-degree edges or to ensure $\rmmp(G) < 3$.
		The next largest vertex partition is $(t-1,t+1)$ with $t^2-1$ edges, each having degrees $t-1$ and $t+1$ at its two ends.
		Hence $\AT_2(n,0) = g(n,3) = \frac{1}{4}n^2 - 1$ if $n$ is even.
	\end{itemize}
\eex

Turning to the case of general $r$, we now determine $f(n,r+1)$.

\bpn
\label{p:fnr}
	Let $r\geq 2$ and $n\geq \binom{r+1}{2}$ be any integers.
	\begin{itemize}
		\item[$(i)$] Writing $n$ in the form $n=tr+\binom{r}{2}+q$ where $0\leq q\leq r-1$,

	\begin{eqnarray}
		f(n, r + 1) & = &
		  \binom{n}{2} - \Bigl( \, \sum_{i=0}^r \binom{t+i}{2} \Bigr) + \binom{t+r-q}{2} \nonumber \\
		  & = &  \frac{1}{2} \Bigl( n^2 - \Bigl( \, \sum_{i=0}^r (t+i)^2 \Bigr) + (t+r-q)^2 \Bigr) \nonumber
	\end{eqnarray}
	attained by a unique complete $r$-partite graph of unequal part sizes.
		\item[$(ii)$] The recursion $f(n+r,r+1) = f(n,r+1) + (r-1)n + \binom{r}{2}$ is valid for all $n \geq \binom{r+1}{2}$.
		\item[$(iii)$] Using the notation of $(i)$, if $r$ is odd, then
\[
	T_r(n) - f(n,r+1) = \frac{1}{24} \left( r^3 - r \right) + \frac{1}{2} \, q(r-q) \leq \frac{1}{24} \, (r-1)(r+1)(r+3) \,.
\]
		\item[$(iv)$] (Caro, Lauri, Zarb \cite[Theorem~3.5]{CLZ-a}) \ If $r\geq 2$ and $n\geq \binom{r+1}{2}$, then
\[
	T_r(n) - f(n,r+1) \leq \frac{1}{24}\left( r^3 + 3r^2 + 8r + 9 \right) .
\]
	\end{itemize}
\epn

\bpf

Suppose that $n$ satisfies the above conditions.

\msk

\nin
$(i)$\quad
	The two expressions on the right-hand side are equal and correctly enumerate the number of edges in the complete $r$-partite graph whose part sizes are $a_i = t+i-1$ for $1\leq i\leq r-q$ and $a_i = t+i$ for $r-q+1 \leq i \leq r$.
	We prove that this size sequence is the unique optimal one.
	
	Assume that $G$ is a complete $r$-partite graph of order $n$ with mutually unequal part sizes, $a_1 < \dots < a_r$, maximizing $e(G)$.
	Once we prove $a_r-a_1 \leq r$, the condition $a_1+\dots+a_r = n$ will admit a just unique choice of the $a_i$ and the proof will be done.
	Suppose on the contrary that  $a_r-a_1 \geq r+1$ holds.
	Then there must occur two integer gaps in the size sequence, say $g_1<g_2$ not occurring among the part sizes, such that $g_1=a_i+1$ and $g_2=a_j-1$ for some $i<j$.
	In that case, however, the modified size sequence obtained by replacing $a_i$ with $g_1$ and $a_j$ with $g_2$ generates more edges, while still sums to $n$ and consists of mutually distinct numbers.
	This contradicts the choice of $G$ and proves the assertion.

\msk

\nin
$(ii)$\quad
	By $(i)$ we see that the unique construction for $n+r$ can be obtained from the one for $n$ by a complete join with $K_r$ minus a star-forest with $r$ components.
	Indeed, each vertex class of the order-$n$ structure is supplemented with one new vertex, and the latter are mutually adjacent.
	This means the omission of exactly $n$ edges from the $rn$ cross-edges of the complete join.

\msk

\nin
$(iii)$\quad
	The formula in $(i)$ determines $f(n,r+1)$.
	To compute $T_r(n)$ we rewrite $n$ to a more convenient form, using the assumption that $r$ is odd:
\[
	n = tr+\binom{r}{2}+q = r \Bigl( t + \frac{r-1}{2} \Bigr) + q \,.
\]
	Thus, the \tur\ graph has $r-q$ parts of size $t + \frac{r-1}{2}$ and $q$ parts of size $t + \frac{r+1}{2}$.
	Routine computation verifies that the difference of the two numbers of edges equals $\frac{1}{24} \left( r^3 - r \right) + \frac{1}{2} \, q(r-q)$.
	Since $r$ is odd, the maximum of $q(r-q)$ is $\frac{1}{4} \left( r^2 - 1 \right)$, attained for $q = r/2 \pm 1/2$.

\msk

\nin
$(iv)$\quad
	Converting the notation of \cite{CLZ-a} to ours, Caro et al.\ proved $\frac{1}{24} \left( (r+1)^3 + 5(r+1) + 3 \right)$ as upper bound, which expands to $\frac{1}{24} \left( r^3 + 3r^2 + 8r + 9 \right)$, for all $r \geq 2$ and $n \geq \frac{r(r+3)}{2}$.
	From this, the proof of $(iv)$ is completed by applying $(ii)$ for the range $\frac{r(r+1)}{2} \leq n < \frac{r(r+3)}{2}$.
\epf

\section{The Albertson--Tur\'an problem with edges of\\ repeated degree}
\label{sec:at}

	In this section we determine $\AT_r(n, s)$ for every $n$ sufficiently large with respect to $r$ and $s$, possibly $s=s(n) = o(n^2)$.
	Recall that the meaning of $r$ is to restrict the Albertson--Tur\'an problem to $r$-colorable graphs, and $s$ puts an upper bound on the number $\mathrm{R}(G)$ of repeated-degree edges in the graph $G$ whose number of edges is to be maximized.
	To simplify formulas we shall use the following shorthand:
	\begin{itemize}
		\item $C_r(n) = T_r(n) - f(n,r+1) = T_r(n) - \left(\binom{n}{2} - Q_r(n)\right)$,
		\item $D_r = \frac{r(r+1)^2}{2}$\,.
	\end{itemize}
	Hence $C_r$ measures how many edges we lose at least when the complete multipartite graphs are restricted to totally unbalanced ones, as compared to the \tur\ graph.
	As a matter of fact, $C_r$ can be expressed explicitly for every $n$, as we showed it in Section \ref{sec:exa}.
	However, at some points the actual bound is unimportant (except that it is independent of $n$) or it suffices to use a rough estimate.

\subsection{A quadratic repeated-degree bound}

	By definition there exists an $r$-chromatic graph $G$ with $e(G)=f(n,r+1)$ which contains no repeated-degree edges.
	In the next lemma we prove that just one more edge makes $\mathrm{R}(G)$ jump to quadratic in $n$. 

\blm
\label{l:R-LB}
	For any integer $r \geq 2$, if $G$ is an $r$-colorable graph of order $n \geq r\bigl(\sqrt{2D_r} + D_r\bigr)$ with more than $ \binom{n}{2} - Q_r(n)$ edges, then
\[
  \mathrm{R}(G) \geq \left(\frac{n}{r} - \sqrt{2D_r} - D_r\right)^2.
\]
\elm

\bpf
We first verify the following simple estimates on $C_r$\,:
\begin{equation}
\label{eq:cr-UB}
 0 \leq C_r(n) \leq D_r \,.
\end{equation}
	The lower bound holds because the Tur\'an optimization permits any part sizes, whereas $Q_r(n)$ requires distinct part sizes.

	For the upper bound, we again write $n$ as $n = tr + \binom{r}{2} + q$, with $t\geq 1$ and $0\leq q\leq r-1$.
	Starting with the sequence $t, t+1,\dots, t+r-1$ and adding 1 to each of its largest $q$ members yields $r$ pairwise distinct positive integers whose sum equals $n$, each differing from $n/r$ by at most $r + 1$.
	Thus
\begin{equation}
\label{eq:UB-Qr}
  Q_r(n) \leq \frac{1}{2}\left(\frac{n^2}{r} + r(r + 1)^2 - n\right).
\end{equation}
	Combining this with the standard Tur\'an bound $T_r(n) \leq \binom{n}{2} - \frac{1}{2}\bigl(\frac{n^2}{r} - n\bigr)$ gives~\eqref{eq:cr-UB}.

	Next, we observe that $\chi(G) = r$ must hold.
	Indeed, using the facts $T_r(n) \geq \left(1 - \frac{1}{r}\right)\frac{n^2}{2} - \frac{r}{8}$ and $T_{r-1}(n) \leq \left(1 - \frac{1}{r-1}\right)\frac{n^2}{2}$, the assumption $n \geq r\bigl(\sqrt{2D_r} + D_r\bigr) > rD_r = r^2(r+1)^2$ implies
\[
  T_r(n) - T_{r-1}(n) \geq \frac{n^2}{2r(r-1)} - \frac{r}{8} > D_r \geq C_r(n) \,,
\]
	so $e(G) > \binom{n}{2} - Q_r(n) = T_r(n) - C_r(n) > T_{r-1}(n)$, ruling out $\chi(G) \leq r - 1$.

	Fix now a proper $r$-coloring $V(G) = V_1 \cup \dots \cup V_r$, denote $n_i = |V_i|$, and let $H$ be the complete $r$-partite graph with color classes $V_1, \dots, V_r$. Put $M = e(H) - e(G)$.
	Since $e(H) \leq T_r(n)$, the inequality \eqref{eq:cr-UB} and the assumption $e(G) > \binom{n}{2} - Q_r(n)$ imply
\begin{equation}
\label{eq:m-bound}
 0 \leq M < C_r(n) \leq D_r \,.
\end{equation}

	Let us call a vertex \emph{affected} if it is incident with a missing edge in $E(H) \setminus E(G)$.
	Since each class $V_k$ is an independent set in $H$, every $e\in E(H) \setminus E(G)$ joins two distinct classes and has at most one vertex in $V_k$.
	So, each class contains at most $M$ affected vertices.
	Moreover, since $e(H) \ge e(G) > \binom{n}{2} - Q_r(n)$, we have
\[
\frac{1}{2}\sum_{i=1}^r n_i^2 - \frac{n}{2} = \sum_{i=1}^r \binom{n_i}{2} < Q_r(n) \le \frac{1}{2}\left(\frac{n^2}{r} + r(r+1)^2 - n\right) = \frac{1}{2}\left(\frac{n^2}{r} - n\right) + D_r,
\]
where the second inequality is just \eqref{eq:UB-Qr}. Consequently,
\[
\sum_{i=1}^r \left(n_i - \frac{n}{r}\right)^2 = \sum_{i=1}^r n_i^2 - \frac{n^2}{r} < 2D_r \,,
\]
and therefore
\begin{equation}
\label{eq:ni-LB}
n_i > \frac{n}{r} - \sqrt{2D_r} \qquad (1 \le i \le r) \,.
\end{equation}

	Due to $e(H) \geq e(G) > \binom{n}{2} - Q_r(n)$ we have $\sum_{i=1}^r \binom{n_i}{2} < Q_r(n)$, so the color classes $V_1, \dots, V_r$ cannot have pairwise distinct sizes.
	Hence there exist indices $i \neq j$ with $|V_i| = |V_j| = t$.
	Let $A_i \subseteq V_i$ and $A_j \subseteq V_j$ be the subsets of unaffected vertices.
	By~\eqref{eq:m-bound} and~\eqref{eq:ni-LB} we have
\[
  |A_i|,\, |A_j| \geq t - M > \frac{n}{r} - \sqrt{2D_r} - D_r \geq 0 \,.
\]
	For every $x \in A_i$ and $y \in A_j$, neither vertex is incident with a missing edge, so $xy \in E(G)$ and $d_G(x) = n - t = d_G(y)$. 
	Thus every edge between $A_i$ and $A_j$ joins two vertices of equal degree in $G$, therefore

\[
  \mathrm{R}(G) \geq |A_i| |A_j| \geq \left( \frac{n}{r} - \sqrt{2D_r} - D_r \right) ^2 ,
\]
	proving the assertion.
\epf

\subsection{Exact determination of $\AT_r(n, s)$}

\btm
\label{thm:at}
	Let $r \geq 2$ be an integer and let $s = s(n) \geq 0$ be any function satisfying $s(n) = o(n^2)$ as $n \to \infty$.
	For every $n$ large enough to satisfy
\begin{equation}
\label{eq:nrs-cond}
 \frac{n}{r} - \sqrt{2D_r} - D_r > \sqrt{s(n)} \,,
\end{equation}
	we have
\[
  \AT_r(n, s) = f(n,r+1) \,.
\]
	In particular, when $s \geq 0$ is constant, the equality holds for all
\[
	n \geq N(r, s) := \left\lfloor r\left(\sqrt{s} + \sqrt{2D_r} + D_r\right) \right\rfloor + 1 \,.
\]
\etm

\bpf
	By Remark \ref{r:LB} the lower bound $\AT_r(n, s) \geq f(n,r+1)$ is valid for all $n$.
	To derive the matching upper bound, suppose that $n$ satisfies~\eqref{eq:nrs-cond}. 
	In particular, $n > r\bigl(\sqrt{2D_r} + D_r\bigr) > rD_r > \binom{r+1}{2}$.
	If $G$ is an $n$-vertex graph with $\chi(G) \leq r$ and $e(G) > f(n,r+1)$, then Lemma~\ref{l:R-LB} and~\eqref{eq:nrs-cond} yield
\[
  \mathrm{R}(G) \geq \left(\frac{n}{r} - \sqrt{2D_r} - D_r\right)^2 > s(n),
\]
	so $G$ is not admissible for $\AT_r(n, s)$. Thus $\AT_r(n, s) = f(n,r+1)$.
\epf

\section{Degree-monotone paths}
\label{sec:dmp}

	Recall that $g(n,r+1)$ asks for the extremal value of $e(G)$ under the condition that degree-monotone paths on $r+1$ vertices (i.e., of length $r$) are forbidden.
	In this section we prove $g(n, r+1) = f(n, r+1)$ for all $n$ sufficiently large with respect to $r$.
	At the end we also derive an explicit threshold for $n$ above which this equality surely holds.
	
	Let us begin with a simple observation.
	Since any complete subgraph of any graph $G$ can be traversed in an increasing order of vertex degrees $d_G(v)$, the defining assumption $\rmmp(G) \leq r$ of $g(n,r+1)$ makes the complete graph $K_{r+1}$ also forbidden.
	Combining this fact with Remark \ref{r:LB}, we immediately obtain:

\blm
\label{l:g-LB-UB}
	For every integer $r \geq 2$ and every $n \geq \binom{r+1}{2}$,
\[
  f(n, r+1) \leq g(n, r+1) \leq T_r(n).
\]
\elm

	As a matter of fact, the upper bound also follows from the following stronger assertion, which is of interest on its own right as well.
	It appeared in \cite{CLZ-a}; to be self-contained, we restate it here with two short proofs.

\blm[\cite{CLZ-a}]
\label{l:chi-mp}
	Every graph $G$ satisfies $\chi(G) \leq \rmmp(G)$.
\elm

\bpf
	Orient each edge of $G$ from its end of smaller degree to higher degree, resolving ties arbitrarily.
	Under this orientation every directed path is degree-monotone.
	Consequently the longest directed path can have at most $\rmmp(G)$ vertices.
	The Gallai--Hasse--Roy--Vitaver theorem \cite{G,H,R,V} states that under this condition the graph in question is $\rmmp(G)$-colorable.
	What is more, algorithmically a proper $\rmmp(G)$-coloring can also be found in linear time \cite{zs-GR}.
	
	Even without reference to this theorem, a direct proof is obtained by putting the vertices in a linear order $v_1, \dots, v_n$ such that $d_G(v_1) \leq \dots \leq d_G(v_n)$, and orienting every edge $v_i v_j \in E(G)$ from $v_i$ to $v_j$ for $i < j$.
	This orientation is acyclic, therefore every subgraph has minimum in-degree 0.
	Sequentially select the sets $S_1,S_2,\dots,S_m$ of vertices of zero in-degree:
	$S_1$ in $G$; $S_2$ in $G-S_1$; $S_3$ in $G-S_1-S_2$; etc.
	Each $S_i$ is independent, hence $\chi(G)\leq m$.
	On the other hand, for each $i=m,m-1,\dots,2$ every vertex of $S_i$ has an in-neighbor from $S_{i-1}$.
	So, starting from $S_m$, we can select a degree-monotone $d_G$-decreasing path $x_mx_{m-1}\dots x_2x_1$ with $x_i\in S_i$ for all $i$.
	Thus, $\rmmp(G)\geq m\geq \chi(G)$, implying the assertion.
\epf

\subsection{Threshold ensuring $g(n,r+1) = f(n,r+1)$}

	In the computations in the sequel we let $h(r)+1$ denote any universal upper bound on the gap between $T_r(n)$ and the distinct-part lower bound $f(n, r+1)$; that is,
\[
  T_r(n) - f(n, r+1) - 1 \leq h(r) \,.
\]
	For instance, $D_r = \frac{r(r+1)^2}{2}$ is a valid choice for $h(r)$, by \eqref{eq:cr-UB}.

\btm
\label{thm:g=f}
	For every fixed integer $r \geq 2$ and every
\[
  n \geq N(r) := \ceil{r\Bigl(\frac{r+1}{2} + h(r) + \sqrt{2h(r) + \frac{r}{4}} \, \Bigr) }
\]
	we have
\[
  g(n, r+1) = f(n, r+1) \,.
\]
\etm

\bpf
	By Remark~\ref{r:LB}, $g(n, r+1) \geq f(n, r+1)$ is valid for all $n \geq \binom{r+1}{2}$; hence we have to prove the reverse inequality.
	By the choice of $N(r)$, every larger $n$ satisfies
\begin{equation}
\label{eq:nr-ineq}
 \frac{n}{r} - \sqrt{2h(r) + \frac{r}{4}} \geq \frac{r+1}{2} + h(r) \,.
\end{equation}

	Suppose for a contradiction that $g(n, r+1) \geq f(n, r+1) + 1$ holds for some $n \geq N(r)$.
	It means that there exists a graph $G$ on $n$ vertices with $e(G) \geq f(n, r+1) + 1$, containing no degree-monotone path of order $r+1$; that is, $\rmmp(G) \leq r$.

	Since $\chi(G) \leq \rmmp(G)$ by Lemma~\ref{l:chi-mp}, this $G$ is a subgraph of a complete $r$-partite graph $H$ on $V(G)$ whose vertex classes $V_1, \dots, V_r$ are independent sets in $G$.
	Moreover,
\begin{equation}
\label{eq:eh-gap}
 e(H) - e(G) \leq T_r(n) - e(G) \leq T_r(n) - f(n, r+1) - 1 \leq h(r) \,.
\end{equation}

	Our next goal is to derive a lower bound on the sizes of the $V_i$.
	Denote $a_i = |V_i|$ for $1 \leq i \leq r$, and write $a_i^*$ for the size of the $i$-th vertex class of $T_r(n)$.
	Then $e(H) = \frac{1}{2}\bigl(n^2 - \sum_{i=1}^r a_i^2\bigr)$ and $T_r(n) = \frac{1}{2}\bigl(n^2 - \sum_{i=1}^r (a_i^*)^2\bigr)$.
	Plugging these into equation~\eqref{eq:eh-gap} we obtain
\begin{equation}
\label{eq:sq-diff}
  \frac{1}{2}\Bigl( \, \sum_{i=1}^r a_i^2 - \sum_{i=1}^r (a_i^*)^2 \Bigr) = T_r(n) - e(H) \leq h(r) \,.
\end{equation}

	Let us write $a_i = \frac{n}{r} + \delta_i$ and $a_i^* = \frac{n}{r} + \delta_i^*$ for reals $\delta_i$ and $\delta_i^*$; certainly $\sum_{i=1}^r \delta_i = \sum_{i=1}^r \delta_i^* = 0$.
	Then the quadratic and linear terms of $n$ in $\sum_{i=1}^r a_i^2 - \sum_{i=1}^r (a_i^*)^2$ cancel out.
	Note further that if $n$ has residue $\rho$ modulo $r$, then $\rho$ of the $\delta_i^*$ equal $(r-\rho)/r$, and $r-\rho$ of them equal $-\rho/r$, thus
\[
	\sum_{i=1}^r (\delta_i^*)^2 = \rho \left( \frac{r-\rho}{r} \right) ^2 + (r-\rho) \left( \frac{\rho}{r} \right) ^2 = \frac{\rho(r-\rho)}{r} \leq \frac{r}{4} \,.
\]
	Substituting this estimate into \eqref{eq:sq-diff} we obtain
\[
	\sum_{i=1}^r \delta_i^2 = 2 \left( T_r(n) - e(H) \right) + \sum_{i=1}^r (\delta_i^*)^2 \leq 2h(r) + \frac{r}{4} \,.
\]
	Thus $|\delta_i| \leq \sqrt{2h(r) + \frac{r}{4}}$ for every $i$.
	Combining this with (\ref{eq:nr-ineq}) yields
\begin{equation}
\label{eq:ai-LB}
 a_i \geq \frac{n}{r} - |\delta_i| \geq \frac{n}{r} - \sqrt{2h(r) + \frac{r}{4}} \geq \frac{r+1}{2} + h(r) \geq 1 \,.
\end{equation}
	From this, we are going to derive the contradiction that a degree-monotone path on more than $r$ vertices is present in $G$.
	
	Since all $a_i$ are positive and they sum to $n$, moreover $e(G) > f(n,r+1) = \binom{n}{2} - Q_r(n)$, two of the vertex classes must have equal size;
	say, $t = |V_1| = |V_2| \geq \frac{r+1}{2} + h(r)$.
	Let $F = E(H) \setminus E(G)$. By~\eqref{eq:eh-gap}, $|F| = e(H) - e(G) \leq h(r)$.
	Since each edge in $F$ touches at most one vertex in $V_1$ and at most one in $V_2$, deleting all vertices incident with $F$ leaves subsets $A_1 \subseteq V_1$ and $A_2 \subseteq V_2$ of sizes
\[
  |A_1| \geq t - |F| \geq t - h(r) \qquad \text{and} \qquad |A_2| \geq t - |F| \geq t - h(r) \,.
\]
	Since the set $A_1 \cup A_2$ is totally untouched, all its vertices have degree $n-t$ in both $G$ and $H$.
	Selecting $m := \lceil t - h(r) \rceil$ vertices from each of $A_1$ and $A_2$ we obtain a $K_{m,m} \subset G$ with constant $d_G$-degree.
	Thus, a Hamiltonian path of this $K_{m,m}$ yields
\[
	\rmmp(G) \geq 2m \geq 2(t-h(r)) \geq r+1 \,.
\]
	This contradiction completes the proof of the theorem.
\end{proof}

	On applying the Caro--Lauri--Zarb bound, the following explicit threshold for equality can be derived.

\bcr
\label{cor:clz}
	We have $g(n, r+1) = f(n, r+1)$ explicitly for all
\[
  n \geq \left\lceil r\left(\frac{r+1}{2} + \frac{r^3 + 3r^2 + 8r - 15}{24} + \sqrt{\frac{r^3 + 3r^2 + 11r - 15}{12}}\right) \right\rceil.
\]
\ecr

\bpf
	Due to Proposition \ref{p:fnr} $(iv)$, the constant $h(r) := \frac{r^3 + 3r^2 + 8r + 9}{24} - 1 = \frac{r^3 + 3r^2 + 8r - 15}{24}$ is a valid upper bound on $T_r(n) - f(n, r+1) - 1$ for all $n \geq \binom{r+1}{2}$.
	Thus the Caro--Lauri--Zarb bound \cite{CLZ-a} applies throughout the range of $n$ specified in the corollary.
	Then $2h(r) + \frac{r}{4} = \frac{r^3 + 3r^2 + 11r - 15}{12}$, and substituting $h(r)$ into Theorem \ref{thm:g=f} completes the proof.
\epf

\section{Connection to degree-monotone paths via\\ repeated-degree edges}
\label{sec:f=g=at}

	Finally, we connect the chromatic-constrained Albertson--Tur\'an problem of Section~\ref{sec:at} directly to the extremal problem for degree-monotone paths of Section~\ref{sec:dmp} via Lemma~\ref{l:R-LB}.

\btm
\label{thm:unified}
	Let $r \geq 2$ be a fixed integer, $D_r = \frac{r(r+1)^2}{2}$, and let $s = s(n) \geq 0$ satisfy $s(n) = o(n^2)$ as $n \to \infty$.
	For every $n$ large enough satisfying
\[
  \frac{n}{r} - \sqrt{2D_r} - D_r > \max\Bigl\{\sqrt{\frac{r-1}{2}\,n},\, \sqrt{s(n)} \, \Bigr\}
\]
	we have
\[
  g(n, r + 1) = \AT_r(n, s) = f(n, r + 1) = \binom{n}{2} - Q_r(n) \,.
\]
\etm

\bpf
	By Remark \ref{r:LB} we have $g(n, r+1) \geq f(n, r+1)$ for all $n \geq \binom{r+1}{2}$. 
	Conversely, let $G$ be any graph on $n$ vertices with $\rmmp (G) \leq r$.
	We have seen in Lemma~\ref{l:chi-mp} that $\chi(G) \leq r$ holds.
	
	Furthermore, let $G_{\mathrm{eq}}$ be the subgraph of $G$ spanned by all repeated-degree edges.
	Any path in $G_{\mathrm{eq}}$ has constant vertex degrees in $G$ and is therefore degree-monotone in $G$, so $G_{\mathrm{eq}}$ contains no path of order $r + 1$.
	Hence, the Erd\H{o}s--Gallai theorem~\cite{EG} implies
\[
  \mathrm{R}(G) = e(G_{\mathrm{eq}}) \leq \frac{r - 1}{2}\,n \,.
\]
	On the other hand, if $e(G) > f(n, r+1) = \binom{n}{2} - Q_r(n)$, then Lemma~\ref{l:R-LB} yields
\[
  \frac{r - 1}{2}\,n \geq \mathrm{R}(G) \geq \left(\frac{n}{r} - \sqrt{2D_r} - D_r\right)^2 ,
\]
	contradicting the choice of $n$. Hence $g(n, r+1) = f(n, r+1)$, and combining this with Theorem~\ref{thm:at} completes the proof.
\epf

\section{Concluding remarks}
\label{sec:last}

\brm[Structure of extremal graphs]
	Due to the results presented in this paper, for any $s = s(n) = o(n^2)$ and all sufficiently large $n$, every extremal graph $G$ attaining $\AT_r(n, s)$ or $g(n, r+1)$ must be a complete $r$-partite graph whose part sizes $1 \leq a_1 < \dots < a_r$ realize $Q_r(n)$.
	Since $Q_r(n)$ has a unique minimizer, the extremal graph is unique up to isomorphism and automatically satisfies $\mathrm{R}(G) = 0$.
\erm

	We close with some natural directions for further work:
\begin{enumerate}
	\item \textbf{Small values of $n$.} Corollary~\ref{cor:clz} establishes $g(n, r+1) = f(n, r+1)$ for all $n$ above an explicit $O(r^4)$ threshold.
	It would be interesting to determine whether $g(n, r+1) = f(n, r+1)$ holds for all $n \geq \binom{r+1}{2}$, or to find the largest (or all) $n$ for which non-complete $r$-partite constructions can beat $f(n, r+1)$.
	\item \textbf{Supersaturation.} Lemma~\ref{l:R-LB} shows that pushing $e(G)$ even one edge above $f(n, r+1)$ among $r$-colorable graphs forces a jump from $0$ to $\Omega(n^2)$ repeated-degree edges.
	Determining the exact minimum number of repeated-degree edges (or of degree-monotone paths of order $r+1$) as a function of the number $e(G) - f(n, r+1)$ of excess edges remains an intriguing supersaturation problem.
	\item \textbf{Saturation.} In the flavor of \cite{EH,KT}, a dual version of the problem is to ask for the \emph{minimum} number of edges in a graph $G$ of order $n$ such that $\mop(G)\leq q$ but $\mop(G+e) > q$ holds whenever a new edge $e$ is inserted.
	This was addressed in \cite{CLZ-b} and remains unresolved so far.
	In fact no new results are known since 2015 in this direction.
\end{enumerate}

\paragraph{Acknowledgement.}
Research of the second author was supported in part
by the ERC Advanced Grant no.\ 101054936 ``ERMiD''.

\paragraph{Usage of AI.}
Gemini 4 Hydrogen was used to help edit the draft and to final check of the computations.


\footnotesize


\begin{thebibliography}{99}

\bibitem{Alb}
M. O. Albertson:
Tur\'an theorems with repeated degrees. 
Discrete Math., 100 (1992), 235--241.

\bibitem{Alb97}
M. O. Albertson:
The irregularity of a graph.
Ars Combin. 46 (1997), 219--225.

\bibitem{CLZ-a}
Y. Caro, J. Lauri, C. Zarb:
Degree monotone paths.
Bull. Inst. Combin. Appl. 74 (2015), 84--102.

\bibitem{CLZ-b}
Y. Caro, J. Lauri, C. Zarb:
The saturation number for the length of degree monotone paths.
Discuss. Math. Graph Theory 35:3 (2015), 557--569.

\bibitem{EG}
P. Erd\H{o}s, T. Gallai:
On maximal paths and circuits of graphs.
Acta Math. Acad. Sci. Hungar., 10 (1959), 337--356.

\bibitem{EH}
P. Erd\H os, A. Hajnal, J. W. Moon:
A problem in graph theory.
Amer. Math. Monthly, 71:10 (1964), 1107--1110.

\bibitem{G}
T. Gallai:
On directed paths and circuits.
In: Theory of Graphs (Proc. Colloq., Tihany, 1966), Academic Press, New York, 1968, pp. 115--118.

\bibitem{H}
M. Hasse:
Zur algebraischen Begr\"undung der Graphentheorie.~I.
Math. Nachr., 28 (1965), 275--290.

\bibitem{KT}
L. Kászonyi, Zs. Tuza:
Saturated graphs with minimal number of edges.
J. Graph Theory, 10:2 (1986), 203--210.

\bibitem{R}
B. Roy:
Nombre chromatique et plus longs chemins d'un graphe.
Rev. Fran\c{c}aise Informat. Recherche Op\'erationnelle, 1:5 (1967), 129--132.

\bibitem{T}
P. Tur\'an:
On an extremal problem in graph theory.
Mat. Fiz. Lapok, 48 (1941), 436--452. (in Hungarian)

\bibitem{zs-GR}
Zs. Tuza:
Graph coloring in linear time.
J. Combin. Theory Ser. B, 55:2 (1992), 236--243.

\bibitem{V}
L. M. Vitaver:
Determination of minimal coloring of vertices of a graph by means of Boolean powers of the incidence matrix.
Dokl. Akad. Nauk SSSR, 147 (1962), 758--759. (in Russian)


\end{thebibliography}
\end{document}